\documentclass[11pt]{article}
\usepackage[letterpaper,margin=1.05in]{geometry}
\usepackage[utf8]{inputenc}

\usepackage{amsfonts,amssymb,amsmath}
\usepackage{ stmaryrd }
\usepackage[T1]{fontenc}
\usepackage{lmodern}
\usepackage{graphicx}
\usepackage{amsthm}
\usepackage{amsmath}
\usepackage{breqn}
\usepackage[shortlabels]{enumitem}
\usepackage{xcolor}
\usepackage{transparent}

\usepackage{xcolor}

\usepackage{biblatex} 
\numberwithin{equation}{section}

\newtheorem{theorem}{Theorem}[section]

\newtheorem{remark}[theorem]{Remark}
\newtheorem{proposition}[theorem]{Proposition}
\newtheorem{definition}[theorem]{Definition}
\newtheorem{corollary}[theorem]{Corollary}
\newtheorem{lemma}[theorem]{Lemma}

\def\N{\mathbb{N}}

\def\R{\mathbb{R}}

\def\S{\mathbb{S}}

\def\d{\,\mathrm d}
\title{Existence of non-compact curve shortening flow}
\author{Žan Bajuk}
\date{}

\begin{document}

\maketitle

\begin{abstract}
    In 1998, Chou and Zhu prove the existence of a non-compact curve shortening flow arising from non-compact proper locally-Lipschitz curve $\gamma_0$ for which both components of $\R^2\backslash\gamma_0(\R)$ have infinite area. In this article we prove the existence of the flow in the remaining case when one of the components of $\R^2\backslash \gamma_0(\R)$ has finite area. We also prove that given a non-compact flow $\gamma$ with initial data $\gamma_0$ and another initial curve $\eta_0$ which does not intersect $\gamma_0$, there exists a non-compact flow $\eta$ starting from $\eta_0$, such that $\gamma$ and $\eta$ do not intersect for all later times where they both exist. This in particular enables us to prove uniqueness of graphical curve shortening flow starting from $L^1_{\text{loc}}(\R)$ initial data.
\end{abstract}

\smallskip

{\small

\smallskip

\par}

\section{Introduction}

Let $I\subseteq [0,\infty)$ be connected. A curve $\gamma:M \times I \rightarrow \R^2$, where $M$ is either $\S^1$ or $\R$, evolves by the curve shortening flow if it satisfies the equation
\begin{equation}
         \begin{split}\label{csf-eq1}
             \frac{d\gamma}{dt} \cdot \nu &= {\kappa},
         \end{split}
\end{equation}
where $\nu$ is a unit normal to $\gamma(\cdot,t)$ and $\kappa$ the geodesic curvature so that $\kappa\nu=\vec{\kappa}$ is the geodesic curvature vector. Whe ask whether given some initial data $\gamma_0$, does a solution always exist and if so, is it unique? Throughout this article, the uniqueness of this equation is understood geometrically, that is, two solutions are identified if the images agree at every time.

In the classical setting, where $\gamma_0$ is a smooth closed embedded loop, it has been shown by Gage--Hamilton \cite{gage1986heat}, Grayson \cite{grayson1987heat} that the flow exists until time $T={A_0}/{(2\pi)}$ when it shrinks like a circle to a point. Here $A_0$ is the area enclosed by the initial curve $\gamma_0$. Uniqueness here comes easily from compactness.

In the non-compact case one needs to be more careful. In the setting where $\gamma_0$ is a non-compact proper embedded curve, it was shown by Peachey \cite{peachey2022geometric}, that in general complete non-compact solutions to \eqref{csf-eq1} without an additional properness assumption need not be unique nor satisfy the avoidance principle with compact solutions without extra assumption on properness. Moreover it was suggested that the right notion is the following. A solution $\gamma:\R \times I \rightarrow \R^2$ to \eqref{csf-eq1} is called \textit{uniformly-proper} if $\gamma$ is proper as a map from $\R\times K$ for each compact $K\subseteq I$. When $\gamma_0$ is a non-compact proper embedded curve, Chou and Zhu \cite{chou1998shortening} managed to prove the existence of a uniformly-proper embedded solution for time $T=\infty$ in the case when $\gamma_0$ is locally-Lipschitz and splits the plane into two regions of infinite area and they further prove the existence for maximal time $T={A_0}/{\pi}$ in the case when $\gamma_0$ is $C^{4,\alpha}$ with asymptotically flat ends, finite total absolute curvature and splits the plane into two regions, one of which with finite area $A_0$. Here and in the rest of the article, a locally-Lipschitz curve is a curve that is locally a Lipschitz function.

 In the class of uniformly-proper solutions, one expects the uniqueness of solutions and the avoidance principle to hold. The best known uniqueness result so far in this class of solutions again comes from Chou and Zhu \cite{chou1998shortening} which says that the solution is unique provided the initial curve $\gamma_0$ has graphical ends. For uniformly-proper solutions graphicality of the ends is preserved by the intersection principle, thus, for initial curves with graphical ends, their uniqueness result holds within the class of uniformly-proper solutions (see Sobnack \cite{sobnack2024geometric} for the discussion regarding the proof).

 To state our resutls more precisely, we briefly introduce some definitions and notation. A consequence of the Jordan curve theorem tells us that $n$ continuous proper embedded planar curves $\gamma_i:\R\rightarrow\R^2$ that are pairwise non-intersecting split the plane into $n+1$ regions. In the case $n\ge2$, denote by $X(\gamma_{1},\ldots,\gamma_{n})$, if it exists, the unique connected component of $\R^2\backslash (\gamma_{1}(\R) \cup \cdots \cup \gamma_{n}(\R))$ with
\[
\partial X(\gamma_{1},\ldots,\gamma_{n}) = \gamma_{1}(\R) \cup \cdots \cup \gamma_{n}(\R).
\]
If $n=1$, let $X(\gamma_1)$ denote one of the connected components of $\R^2\backslash\gamma_1(\R)$.

Let $\gamma_1,\gamma_2:\R\rightarrow\R^2$ be continuous proper embedded curves. When they are mutually non-intersecting, it is natural to define \textit{the area between} $\gamma_1$ \textit{and} $\gamma_2$ to be
\begin{equation}\label{ar-def1}
    A(\gamma_1,\gamma_2) = \mathcal{L}^2(X(\gamma_1,\gamma_2))
\end{equation}
where $\mathcal{L}^2$ is the 2-dimensional Lebesgue measure. In the case where $\gamma_1$ and $\gamma_2$ might intersect and both split $\R^2$ into two domains of infinite area we define
\[
A(\gamma_1,\gamma_2) = \inf_{\eta_1,\eta_2}A(\eta_1,\eta_2)
\]
where the infimum runs over all pairs of continuous proper embedded curves $\eta_1,\eta_2:\R\rightarrow\R^2$ that are mutually non-intersecting, such that
\[
\gamma_1(\R)\cup\gamma_2(\R)\subseteq X(\eta_1,\eta_2).
\]
Note that if $\gamma_1$ and $\gamma_2$ are mutually non-intersecting, then this coincides with \eqref{ar-def1} and in the case where $\gamma_1(\R)$ and $\gamma_2(\R)$ are graphs of some continuous functions $u_{\gamma_1}$ and $u_{\gamma_2}$  it coincides with $\|u_{\gamma_1}-u_{\gamma_2}\|_{L^1(\R)}$. In the case $n\ne2$, if $X(\gamma_{1},\ldots,\gamma_{n})$ exists, we set
\[
A(\gamma_1, \ldots, \gamma_n) = \mathcal{L}^2(X(\gamma_1, \ldots, \gamma_n)).
\]
In what follows the curves $\gamma^i:\R\times[0,T]\rightarrow\R^2$, $i\in\{1,\ldots,n\}$, will evolve by the uniformly-proper curve shortening flow. For $n\ge2$, if we assume the curves stay pairwise non-intersecting for all $t>0$ then $X(\gamma^1(\cdot,t),\ldots,\gamma^n(\cdot,t))$ exists for all $t>0$ if it exists at $t=0$. For $n=1$, we choose an orientation for $\gamma^1$. If there exists a component of $\R^2\backslash\gamma^1(\R,0)$ with finite area let $X(\gamma^1(\cdot,0))$ be that component, otherwise pick either. Then with $X(\gamma^1(\cdot,t))$ denote the component on the same side of the curve for all $t$ where the flow is defined. Note that for $n=2$ the area $A(\gamma^1(\cdot,t),\gamma^2(\cdot,t))$ exists for all $t>0$ no matter the intersections.

Slightly modifying methods of Chou and Zhu \cite{chou1998shortening}, in the article we prove the following.

\begin{theorem}\label{fin-ar-ex-thm}
    Let $\gamma_0:\R\rightarrow\R^2$ be locally-Lipschitz  proper embedded curve with $A_0=A(\gamma_0)<\infty$. There exists a uniformly proper embedded solution $\gamma:\R\times[0,A_0/(2\pi))\rightarrow \R^2$ to \eqref{csf-eq1} with $\gamma_0=\gamma(\cdot,0)$.
\end{theorem}

This gives existence in the remaining non-compact case. We believe that the existence time can be improved and that the maximal time is $A_0/\pi$. We also prove the following existence theorem.

\begin{theorem}\label{ex-av-thm}
    Let $\gamma:\R \times [0,T]\rightarrow\R^2$ be a uniformly-proper embedded solution to \eqref{csf-eq1} such that $\gamma_0 =\gamma(\cdot,0)$ is locally-Lipschitz. Let $\eta_0:\R\rightarrow\R^2$ be any proper embedded locally-Lipschitz curve that is disjoint from $\gamma_0$, such that the component of $\R^2\backslash\eta_0(\R)$ that does not contain $\gamma_0$ has infinite area and denote $A_0 = A(\eta_0)\in (0,\infty]$. Then there exists a uniformly-proper embedded solution $\eta : \R \times [0,A_0/(4\pi)) \rightarrow \R^2$ to \eqref{csf-eq1} with $\eta_0=\eta(\cdot,0)$  depending only on $\gamma_0$, $\eta_0$ and $T$  such that $\gamma(\cdot,t)$ and $\eta(\cdot,t)$ are disjoint for all $t\in [0,T]\cap[0,A_0/(4\pi))$.  
\end{theorem}

We may get the following corollaries.

\begin{proposition} \label{ar-est-pr}
    Let $\gamma^1,\gamma^2:\R \times [0,T]\rightarrow\R^2$ be  uniformly-proper embedded (not necessarily mutually non-intersecting) solutions to the curve shortening flow such that both $\gamma_0^1 =\gamma_1(\cdot,0)$ and  $\gamma_0^2=\gamma^2(\cdot,0)$ are locally-Lipschitz and divide $\R^2$ into two regions of infinite area. Then $A(\gamma_0^1,\gamma_0^2) = A_0 < \infty$, implies
    \[
        A(\gamma^1(\cdot,t),\gamma^2(\cdot,t))\le A_0 + 2\pi t
    \]
    for all $t\in[0,T]$.
\end{proposition}

This result has been known before in the graphical setting \cite[Proposition 4.3.38]{sobnack2024geometric}. By setting $\gamma_0^1=\gamma_0^2$ we get the following corollary.

\begin{corollary} \label{ar-est-co}
    Let $\gamma_1,\gamma_2:\R \times [0,T]\rightarrow\R^2$ be  uniformly-proper embedded solutions to the curve shortening flow such that $\gamma_0 =\gamma_1(\cdot,0)=\gamma_2(\cdot,0)$ is locally-Lipschitz and divides $\R^2$ into two regions of infinite area. Then
    \[
        A(\gamma_1(\cdot,t),\gamma_2(\cdot,t))\le2\pi t
    \]
    for all $t\in[0,T]$.
\end{corollary}

\begin{proposition}\label{ex-area-pr}
    Let $\gamma_0, \eta_0:\R\rightarrow\R^2$ be any 2 pairwise non-intersecting proper embedded smooth curves, such that each of them divides $\R^2$ into 2 regions with infinite area and together they enclose a region with finite area $A_0$, i.e. $A_0=A(\gamma_0,\eta_0)<\infty.$ Then there exist uniformly-proper solutions $\gamma,\eta : \R \times [0,T_0) \rightarrow \R^2$ to \eqref{csf-eq1} with $\gamma_0=\gamma(\cdot,0)$, $\eta_0=\eta(\cdot,0)$ where $T_0=\min\{A(\gamma_0),A(\eta_0)\}/(4\pi)$ such that $\gamma(\cdot,t)$ and $\eta(\cdot,t)$ are disjoint for all $t\in[0,T_0)$ and
    \[
    A(\gamma(\cdot,t),\eta(\cdot,t))\le A_0
    \]
    for all $t\in[0,T_0)$.
\end{proposition}

\begin{remark}
    We expect that one should indeed have $A(\gamma(\cdot,t),\eta(\cdot,t)) = A_0$ for all $t>0$ in Proposition~\ref{ex-area-pr} for all solutions (see Lemma~\ref{lem-ar}). Yet we believe that this might be as difficult as the uniqueness problem for non-compact uniformly-proper curves solving \eqref{csf-eq1}. Indeed, for example, if one could even prove that $$A(\gamma(\cdot,t),\eta(\cdot,t)) \le A_0$$ holds for \textit{any} pair of uniformly-proper solutions, then one could use this in combination with Theorem~\ref{ex-av-thm} to prove uniqueness.
\end{remark}

\begin{remark}\label{av-pr-remark}
    Another one of the simple uses of Theorem~\ref{ex-av-thm} is that provided $\eta_0:\R\rightarrow\R^2$ is any proper embedded locally-Lipschitz curve that also divides $\R^2$ into 2 regions with infinite area and it is known that there exists a \textit{unique} uniformly-proper solution $\eta$ to \eqref{csf-eq1} with $\eta_0$ as the initial condition, then $\eta$ respects the avoidance principle with any uniformly-proper solution to \eqref{csf-eq1}. This is true as the constructed solution from Theorem~\ref{ex-av-thm} will always be \textit{the} solution $\eta$. In particular, the uniformly-proper curve shortening flow with graphical ends respects the avoidance principle.
\end{remark}

While the above looks like an off-hand remark, this is actually the key observation of the usefulness of the above existence statements! Indeed! Applying the known uniqueness results to these existence propositions strengthens these propositions into results that hold for \textit{the} solution from the uniqueness class and not \textit{just} for the constructed solution. Knowing that the curve shortening flow starting from smooth graphs is unique is what will allow us to use both Theorem~\ref{ex-av-thm} and Proposition~\ref{ex-area-pr} at once which will together give a uniqueness theorem for solutions coming out of rough initial data. We explain what we mean by this in the remainder of this section.

One direction of generalizing the non-compact proper setting is by restricting ourselves to flowing from entire graphs and starting the flow from rough initial data. In this graphical setting the equation \eqref{csf-eq1} simplifies to a standard parabolic PDE. The function $u:\R\times I \rightarrow\R$ satisfies the graphical curve shortening flow if it solves the equation
\begin{equation}\label{gcsf-eq}
    u_t = \frac{u_{xx}}{1+u_x^2}.
\end{equation}
It can be shown that a uniformly-proper solution to the curve shortening flow starting from an entire graph stays an entire graph and moreover the solution to the graphical curve shortening flow corresponds to a uniformly-proper curve shortening flow. It has been shown in Sobnack \cite{sobnack2024geometric} that in this setting there exists a solution for time $T=\infty$ starting from any non-atomic Radon measure in some weak sense. It was shown by Chou and Kwong \cite{chou2020general} with improvement by Sobnack \cite{sobnack2024geometric} that if the initial function is in $L^p_{\text{loc}}(\R)$ for $p>1$ and the data is attained in the $L^p_{\text{loc}}(\R)$ topology, then such a solution is unique in the class of graphical curve shortening flows (and consequently in the class of uniformly-proper curve shortening flows). In particular, we have the following.

\begin{theorem}[\cite{sobnack2024geometric}, \cite{chou2020general}]
Let $u_0 \in L^p_{\text{loc}}(\R)$ for $p\in [1,\infty)$. There exists a solution $u\in C^\infty_{\text{loc}}(\R\times(0,\infty))$ to the graphical curve shortening flow such that 
\[
u(\cdot,t) \rightarrow u_0
\]
in $ L^p_{\text{loc}}(\R)$ as $t \rightarrow 0$.

Moreover, if $p>1$ and $v \in C^\infty_{\text{loc}}(\R\times(0,T])$ for $T>0$ is a solution to the graphical curve shortening flow such that
\[
v(\cdot,t) \rightarrow u_0
\]
in $ L^p_{\text{loc}}(\R)$ as $t \rightarrow 0$, then $u=v$ on $\R\times (0,T]$.
\end{theorem}

The endpoint $p=1$ needs a different approach. Using the above existence results we extend the uniqueness to this remaining case.

\begin{theorem}\label{l1-uniq-th}
Let $u_0 \in L^1_{\text{loc}}(\R)$. If $u,v \in C^\infty_{\text{loc}}(\R\times(0,T])$ for $T>0$ are solutions to the graphical curve shortening flow such that
\[
u(\cdot,t), v(\cdot,t) \rightarrow u_0
\]
in $ L^1_{\text{loc}}(\R)$ as $t \rightarrow 0$, then $u = v$.
\end{theorem}

\section{Intersection functions}

The avoidance and the intersection principle are often crucial tools in curve shortening flow. In some of our proofs it will be important to keep track of not only the number of intersections but also of their order. To do this, we define \textit{intersection functions} and rewrite the avoidance and intersection principle in this language.

\begin{definition}
Let $\gamma_i:M_i\times [0,T]\rightarrow\R^2$, where $M_i\in \{\S^1,\R\}$, $i=1,2$, be continuous and proper maps. We say that $\vec{p}\in C(I,\R^2)$, where $I\subseteq[0,T]$ is an interval, is an \textit{intersection function} for $\gamma_1$ and $\gamma_2$, if $$\vec{p}(t)\in\gamma_1(M_1,t)\cap\gamma_2(M_2,t)$$ for every $t\in I$. Moreover, we say that it is \textit{maximal}, if for any other intersection function $\vec{q}:J\rightarrow\R^2$, such that $I\subseteq J$ and $\vec{q}|_I=\vec{p}$, we have $I=J$. Lastly, by
\[
\mathcal{I}_{\gamma_1,\gamma_2} = \{\vec{p}:I\rightarrow\R^2 \ | \ \vec{p} \text{ a maximal intersection function of } \gamma_1,\gamma_2, \ I\ne\{0\}  \},
\]
we denote a set of all maximal intersection functions of curves $\gamma_1$ and $\gamma_2$, excluding those that only exist at time $t=0$.
\end{definition}

For a general pair of evolving curves, the set $\mathcal{I}_{\gamma_1,\gamma_2}$ might be too big to be of any reasonable use (i.e. when the curves intersect on a continuous set), yet if the curves evolve by the curve shortening flow, the intersection functions behave as expected.

\begin{proposition}\label{av-pr-compact}
    Let $\gamma_1: \S^1\times[0,T]\rightarrow\R^2$ and $\gamma_2:M\times[0,T]\rightarrow\R^2$, where $M\in\{\S^1,\R\}$, be uniformly-proper embedded solutions to \eqref{csf-eq1}. If $\gamma_1(\S^1,0)\ne\gamma_2(M,0)$ then
    \begin{enumerate}[a)]
        \item for each $t\in(0,T]$ there exist only finitely many $\vec{p}|_{[t,T]\cap I}$ where $\vec{p}:I\rightarrow\R^2$ in $\mathcal{I}_{\gamma_1,\gamma_2}$,
        \item if $\vec{p}_0 \in \gamma_1(\S^1,t)\cap\gamma_2(M,t)$ for some $t\in(0,T]$, there exists $\vec{p}\in\mathcal{I}_{\gamma_1,\gamma_2}$, such that $\vec{p}(t)=\vec{p}_0$,
        \item if $\vec{p}:I\rightarrow\R^2$ is in $\mathcal{I}_{\gamma_1,\gamma_2}$, then $I=[0,a]$, for some $a\in(0,T]$,
        \item if $\vec{p}:[0,a]\rightarrow\R^2$ is in $\mathcal{I}_{\gamma_1,\gamma_2}$ for some $a\in (0,T)$, then there exists $\vec{q}:[0,a]\rightarrow\R^2$ in $\mathcal{I}_{\gamma_1,\gamma_2}$, $\vec{q}\ne\vec{p}$, such that $\vec{q}(a)=\vec{p}(a)$.
    \end{enumerate}
\end{proposition}
\begin{proof}
    The proof immediately follows from the work of Angenent. If $\gamma_1$, $\gamma_2$ intersect at a point $\vec{p}_0$, by choosing the correct axis, we can locally write $\gamma_1$, $\gamma_2$ as graphs of the functions $u_{\gamma_1}$, $u_{\gamma_2}$ solving the graphical curve shortening flow around $\vec{p}_0$. Statement b) follows from applying \cite[Lemma 5.4]{angenent1988solution} to $u_{\gamma_2}-u_{\gamma_1}$. Statements a), c), d) now follow directly from the full statement of the intersection principle \cite{angenent1991parabolic}.
\end{proof}

In the case where both curves are non-compact and uniformly-proper it is not yet known whether the avoidance and the intersection principle hold, yet we can still prove some basic observations that will be useful to us.

\begin{proposition}\label{av-pr-obs}
    Let $\gamma_1,\gamma_2:\R\times[0,T]\rightarrow\R^2$  be uniformly-proper embedded solutions to \eqref{csf-eq1}. If $\gamma_1(\R,0)\ne\gamma_2(\R,0)$ then 
    \begin{enumerate}[a)]
        \item the set $\gamma_1(\R,t)\cap\gamma_2(\R,t)$ is discrete for $t\in(0,T]$ and thus for each $t\in(0,T]$ there exist at most countably many $\vec{p}|_{[t,T]\cap I}$ where $\vec{p}:I\rightarrow\R^2$ in $\mathcal{I}_{\gamma_1,\gamma_2}$,
        \item if $\vec{p}_0 \in \gamma_1(\R,t)\cap\gamma_2(\R,t)$ for some $t\in(0,T]$, there exists $\vec{p}\in\mathcal{I}_{\gamma_1,\gamma_2}$, such that $\vec{p}(t)=\vec{p}_0$,
        \item if $\vec{p}:I\rightarrow\R^2$ is in $\mathcal{I}_{\gamma_1,\gamma_2}$ and $I=[a,b]$ or $I=[a,b)$ for some $a,b\in[0,T]$, then $a=0$,
        \item if $\vec{p}:I\rightarrow\R^2$ is in $\mathcal{I}_{\gamma_1,\gamma_2}$ and $I=(a,b]$ or $I=(a,b)$ for some $a,b\in[0,T]$, then $\limsup_{t\rightarrow a^+}|\vec{p}(t)|=\infty$.
    \end{enumerate}
\end{proposition}
\begin{remark}
    Statement c) says that new intersections cannot start in the interior. However, we cannot rule out new intersections coming in from infinity.
\end{remark}
\begin{proof}
        Statement b) follows in the same way as in Proposition~\ref{av-pr-compact}. Statement a) follows from the fact that solutions to \eqref{csf-eq1} are analytic in space. Statements c) and d) follow by applying results of the intersection principle locally (see Sobnack \cite[Section 2.4]{sobnack2024geometric}).
\end{proof}

\section{Limit of solutions}

Let $\gamma_i:\R\times(0,T]\rightarrow\R^2$ for $i\in\N$ and $\gamma:\R\times(0,T]\rightarrow\R^2$ be smooth maps. We say that a sequence $(\gamma_i)_{i\in\N}$ converges to $\gamma$ \textit{smoothly locally as graphs} if for each $(x_0,t_0)\in\R\times(0,T]$ there are fixed spatial coordinates around $\gamma(x_0,t_0)$ on which the arcs of $\gamma_i$ and $\gamma$ can be represented as functions $u_i$ and $u$ on a common space-time rectangle $I\times J$ for $i$ big enough with $u_i\rightarrow u$ in $C^\infty_{\text{loc}}(I\times J)$.  Denote $\gamma_i\xrightarrow{g} \gamma$. For maps defined on $\R\times[0,T]$, $\gamma_i\xrightarrow{g} \gamma$ refers to their restriction to $\R\times(0,T]$.

Following the proof in \cite[Section 4]{chou1998shortening} and extracting the main argument, we get the proposition.
\begin{proposition}[\cite{chou1998shortening}]\label{fun-con-infin-ar}
    Let $\gamma_0:\R\rightarrow\R^2$ be proper embedded locally-Lipschitz curve that divides $\R^2$ into 2 regions with infinite area. Let $\gamma^i:\R \times [0,T]\rightarrow\R^2$ be a sequence of uniformly-proper embedded solutions to \eqref{csf-eq1} such that $\gamma^i_0 =\gamma^i(\cdot,0)$ is locally-Lipschitz. If for every $R>0$ there exists $i'\in \N$ such that for every $i\ge i'$ we have $\gamma_0(\R)\cap \overline{B}_R(0) = \gamma_0^i(\R)\cap \overline{B}_R(0)$, then there exists a subsequence $\gamma^{i_j}$ and a uniformly-proper embedded solution $\gamma:\R\times[0,T]\rightarrow\R^2$ to \eqref{csf-eq1} with $\gamma(\cdot,0)=\gamma_0$ and $\gamma^{i_j}\xrightarrow{g} \gamma$.
\end{proposition}

We may choose a different construction to adapt the proof of \cite[Section 4]{chou1998shortening} to get the finite area case. This construction also works for the infinite area case.

\begin{proposition}\label{fun-con-fin-ar}
    Let $\gamma_0:\R\rightarrow\R^2$ be proper embedded locally-Lipschitz with $A_0=A(\gamma_0)<\infty$. Let $\gamma^i:\R \times [0,T]\rightarrow\R^2$ be a sequence of uniformly-proper embedded solutions to \eqref{csf-eq1} such that $\gamma^i_0 =\gamma^i(\cdot,0)$ is locally-Lipschitz. If for every $R>0$ there exists $i'\in \N$ such that for every $i\ge i'$ we have $\gamma_0(\R)\cap \overline{B}_R(0) = \gamma_0^i(\R)\cap \overline{B}_R(0)$, then there exists a subsequence $\gamma_{i_j}$ and a uniformly-proper embedded solution $\gamma:\R\times([0,T]\cap[0,A_0/(4\pi)))\rightarrow\R^2$ to \eqref{csf-eq1} with $\gamma(\cdot,0)=\gamma_0$ and $\gamma_{i_j}\xrightarrow{g} \gamma$.
\end{proposition}

\begin{proof}
    Denote by $X'(\gamma_0)$ the other component of $\R^2\backslash \gamma_0(\R)$. Fix $0< S \le T$, $S< A_0/(4\pi)$. Take $\varepsilon>0$ such that $A_0/2 - \varepsilon > 2\pi S$. There exist compact simply-connected sets $\Gamma_1,\Gamma_2,\Pi_1,\Pi_2\subseteq\R^2$ with smooth boundary such that
    \begin{itemize}
        \item $\mathcal{L}^2(\Gamma_i),\mathcal{L}^2(\Pi_i)>A_0/2-\varepsilon$ for $i=1,2$,
        \item $\Gamma_1,\Pi_1\subseteq \mathring{X}(\gamma_0)$, $\Gamma_2,\Pi_2\subseteq \mathring{X'}(\gamma_0)$,
        \item $\Gamma_i\cap\Pi_i = \emptyset$ for $i=1,2$.
    \end{itemize}
    Then there exist simply-connected compact sets $\Sigma, \Sigma'\subseteq\R^2$ with smooth boundary such that
    \begin{itemize}
        \item $\Sigma \subseteq \mathring{\Sigma}'$,
        \item $\Pi_1\cup \Pi_2 \subseteq \mathring{\Sigma}$,
        \item $\Gamma_1\cup\Gamma_2\subseteq \R^2\backslash \Sigma'$,
        \item $\partial\Sigma$ and $\partial\Sigma'$ each intersects $\gamma_0(\R)$ exactly two times and transversely.
    \end{itemize}
    Finally there exist simply-connected compact sets $\Lambda, \Lambda'\subseteq\R^2$ with smooth boundary such that
    \begin{itemize}
        \item $\Gamma_1\cup\Gamma_2\subseteq \mathring{\Lambda}$,
        \item $\Lambda\cap\Sigma' = \emptyset$
        \item $\Lambda\cup\Sigma' \subseteq \mathring{\Lambda}'$,
        \item $\partial\Lambda$ and $\partial\Lambda'$ each intersects $\gamma_0(\R)$ exactly two times and transversely.
    \end{itemize}

    \begin{figure}[h]
    \centering
    
        \def\svgwidth{0.85\textwidth} 
        
        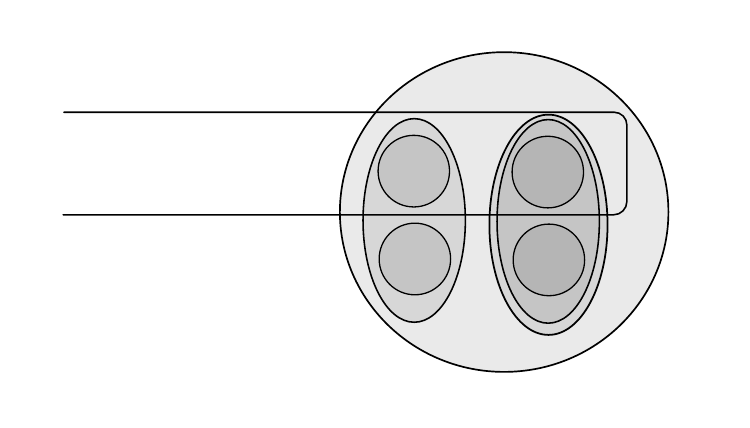 
        \caption{Sketch of the construction used in Proposition~\ref{fun-con-fin-ar}.}
        \label{fig:prop-lim}
    \end{figure}
    
    A sketch of the final construction can be seen in Figure~\ref{fig:prop-lim}. Now just as in \cite[Section 4]{chou1998shortening} foliate the annulus $\Lambda'\backslash\mathring{\Lambda}$ with nested loops $\{\lambda_s\}_{s\in[0,1]}$ such that
    \begin{itemize}
        \item $\partial\Lambda = \lambda_0$ and $\partial\Lambda' = \lambda_1$,
        \item $\lambda_s$ intersects $\gamma_0(\R)$ exactly two times and transversely for all $s\in[0,1]$.
    \end{itemize}
    Similarly we now foliate $\R^2\backslash\mathring{\Sigma}$ with nested loops $\{\sigma_s\}_{s\in[0,\infty)}$ such that
    \begin{itemize}
        \item $\partial\Sigma = \sigma_0$,
        \item $\sigma_s$ intersects $\gamma_0(\R)$ exactly two times and transversely for all $s\in[0,\infty)$,
        \item for every compact set $K\subseteq \R^2$ exists $s_K\ge0$ such that $\sigma_{s} \subseteq \R^2\backslash K$ for all $s\ge s_K$.
    \end{itemize}
    Denote by $\lambda_s(t)$ and $\sigma_s(t)$ the evolution of $\lambda_s$ and $\sigma_s$ respectively by the curve shortening flow at time $t$. By construction the flow exists at least for time $S$.
    
    Take any $R>0$ so that $\Lambda'\subseteq B_R(0)$. There exists $s_R$ such that $\sigma_{s} \subseteq \R^2\backslash \overline{B}_{\sqrt{R^2+2T+1}}(0)$ for all $s\ge s_R$. Let $M>0$ be such that $\sigma_{s_R}\subseteq{B}_M(0)$. There exists $i'\in\N$ such that for every $i\ge i'$ we have
    $$\gamma_0(\R)\cap \overline{B}_M(0) = \gamma_0^i(\R)\cap \overline{B}_M(0).$$
    
    Denote by $\partial\Gamma_i(\cdot)$ and $\partial\Pi_i(\cdot)$ for $i=1,2$ the boundaries evolving in time by the curve shortening flow. As in \cite[Section 4]{chou1998shortening}, $\Gamma_1(t)$ and $\Gamma_2(t)$ stay inside $\lambda_0(t)$ and on the opposite sides of $\gamma^i(\cdot,t)$ by the avoidance principle. By the intersection principle $\lambda_s(t)$ must have exactly two intersections at time $t$ and are transversal for every $s\in[0,1]$, $t\in[0,S]$. In the same way $\partial\Pi_1(t)$ and $\partial\Pi_2(t)$ provide the barriers for $\sigma_s(t)$ which thus have exactly two intersections at time $t$ and are transversal for every $s\in[0,s_R]$, $t\in[0,S]$.
    
    Applying the angle estimate and the interior estimates of \cite[Section 4]{chou1998shortening} we now get from foliation $\{\lambda_s\}_{s\in[0,1]}$ the convergence of $\gamma^i$ on
    $$\bigcup_{(s,t)\in[\delta,1-\delta]\times[\delta,S]}\lambda_s(t)\times\{t\}$$
    for every $\delta>0$. Similarly we now get from foliation $\{\sigma_s\}_{s\in[0,s_R]}$ the convergence of $\gamma^i$ on
    $$\bigcup_{(s,t)\in[\delta,s_R-\delta]\times[\delta,S]}\sigma_s(t)\times\{t\}$$
    for every $\delta>0$. Using diagonal subsequence we get a convergence on
    \begin{align*}
        \bigcup_{(s,t)\in(0,1)\times(0,S]}\lambda_s(t)\times\{t\}\bigcup_{(s,t)\in(0,s_R)\times(0,S]}\sigma_s(t)\times\{t\} \\ \supseteq \bigcup_{t\in(0,S]}\Sigma'(t)\times\{t\} \bigcup_{t\in(0,S]}(B_R(0)\backslash\Sigma(t))\times\{t\}
    \end{align*}
    which covers $B_R(0)\times (0,S]$ where we denoted by $\Sigma(t)$ and $\Sigma'(t)$ the simply-connected compact sets with boundary $(\partial \Sigma)(t)$ and $(\partial \Sigma')(t)$ respectively, where we flow $\partial\Sigma$ and $\partial\Sigma'$ by the curve shortening flow. This follows by noting that the $\lambda$-foliation covers $\Sigma'(t)$ by the avoidance principle and that $\sigma_{s_R}(t)$ always encloses $\overline{B}_R(0)$ by the avoidance principle. Letting $R\rightarrow\infty$ proves that $\gamma_{i_j}\xrightarrow{g} \gamma$ on $\R\times(0,S]$ for some subsequence $\gamma_{i_j}$ for some $\gamma:\R\times[0,S]\rightarrow\R^2$. The argument as in \cite[Section 4]{chou1998shortening} proves that $\gamma(\cdot,0) = \gamma_0$. To prove uniform-properness, after fixing $R>0$, take $s\in(0,s_R)$ such that $\sigma_s(t)$ encloses $\overline{B}_R(0)$ for all $t\in[0,S]$. Then $\gamma(\cdot,t)$ has 2 intersections with $\sigma_s(t)$ for all $t\in[0,S]$ and these intersections have continuous parameter values on $[0,S]$. Thus $\gamma^{-1}(\overline{B}_R(0))$  stays between those values and thus the preimage must be bounded.
    
    If $A_0/(4\pi)>T$ taking $S\rightarrow A_0/(4\pi)$ and then taking another diagonal subsequence gives us $\gamma_{i_j}\xrightarrow{g} \gamma$ on the asserted time interval. 
\end{proof}

\section{Proofs}

\begin{proof}[Proof of Theorem \ref{fin-ar-ex-thm}]
    Take a sequence of proper embedded locally-Lipschitz curves $\gamma^i_0:\R\rightarrow\R^2$ that divide $\R^2$ into 2 regions with infinite area such that $\gamma_0(\R)\cap \overline{B}_i(0) = \gamma_0^i(\R)\cap \overline{B}_i(0)$ for all $i\in\N$. There exist uniformly-proper embedded solutions $\gamma^i:\R \times [0,\infty)\rightarrow\R^2$ to (\ref{csf-eq1}) with  $\gamma^i_0 =\gamma^i(\cdot,0)$. Applying Proposition~\ref{fun-con-fin-ar} gives us a solution $\gamma$ on $[0,T_1)$ where $T_1=A_0/(4\pi)$. Note that for any $\varepsilon>0$, there exists a smooth compact loop $\Gamma$ such that $\Gamma\subseteq X(\gamma_0)$ and that the bounded component of $\R^2\backslash\Gamma$ has area at least $A(\gamma_0)-\varepsilon$. Since $\Gamma(t) \subseteq X(\gamma(\cdot,t))$ by the avoidance principle, letting $\varepsilon\rightarrow 0$ we have $A(\gamma(\cdot,t))\ge A_0-2\pi t$. Thus we can start the flow again from $\gamma(\cdot,A_0/(4\pi))-\varepsilon$ for any small enough $\varepsilon>0$ with an area at least $A_0/2+2\pi \varepsilon$. Keep iterating and restarting the flow as in the proof of \cite[Proposition 3.3]{chou1998shortening} we obtain the flow on $[0,A_0/(2\pi))$.
\end{proof}

\begin{proof}[Proof of Theorem~\ref{ex-av-thm}]

    Let $\Omega_1$ be the component of $\R^2\backslash\eta_0(\R )$ that does not contain $\gamma_0$ and has infinite area by the assumption. Denote the other component by $\Omega_2$. Similarly let $\Omega'_1$ be the component of $\R^2\backslash\gamma_0(\R )$ that contains $\Omega_1$. In particular, it has infinite area. Denote the other component by $\Omega'_2$.

    We will construct a sequence of solutions $\eta^i:\R\times[0,T]\rightarrow\R^2$ to \eqref{csf-eq1} with $\eta^i(\cdot,0)=\eta^i_0$, the limit of which will be $\eta$, satisfying all of the wanted conditions.

    A sketch of the final construction can be seen in Figure~\ref{fig:prop1}. Of help might also be the topological picture of the construction which can be seen in Figure~\ref{fig:thm-topo}. We hope that the figures will make following the construction in the proof easier. As $\gamma_0$ and $\eta_0$ are initially mutually non-intersecting, the possible intersections between $\gamma$ and $\eta$ could only come in from infinity. Looking at the figure, the idea of the construction is that the possible intersections between $\gamma(\cdot, t)$ and $\eta(\cdot,t)$ cannot come inside $\Sigma^i(t)$ (and thus inside $B_{R_i}(0)$) as they get stopped by $\Gamma^i(t)$. Thus as $R_i\rightarrow\infty$ we get that $\gamma(\cdot, t)$ and $\eta(\cdot,t)$ must be disjoint.

    \begin{figure}[h]
    \centering
    
        \def\svgwidth{0.85\textwidth} 
        
        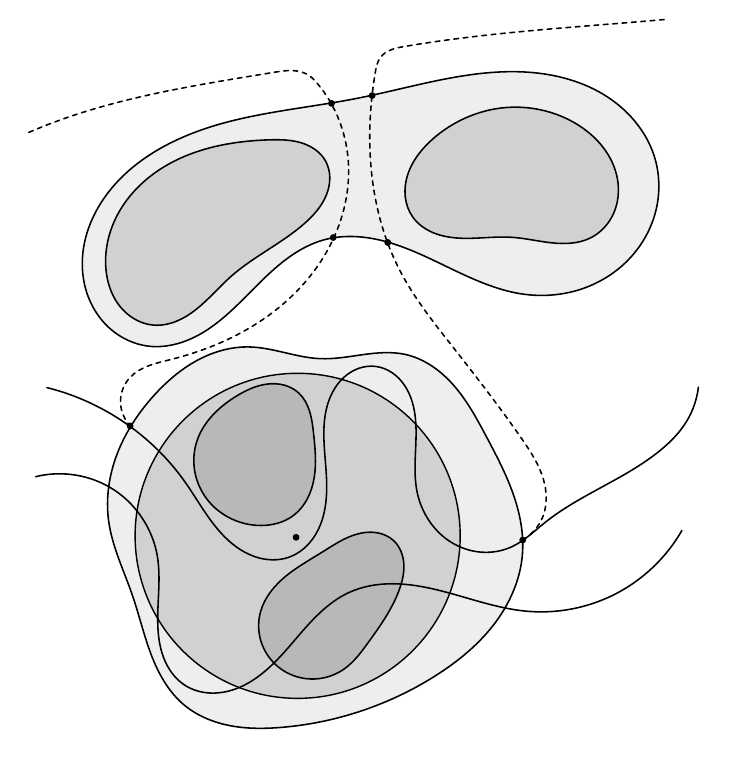 
        \caption{Sketch of the construction used in Theorem~\ref{ex-av-thm}.}
        \label{fig:prop1}
    \end{figure}

    \begin{figure}[h]
    \centering
    
        \def\svgwidth{0.85\textwidth} 
        
        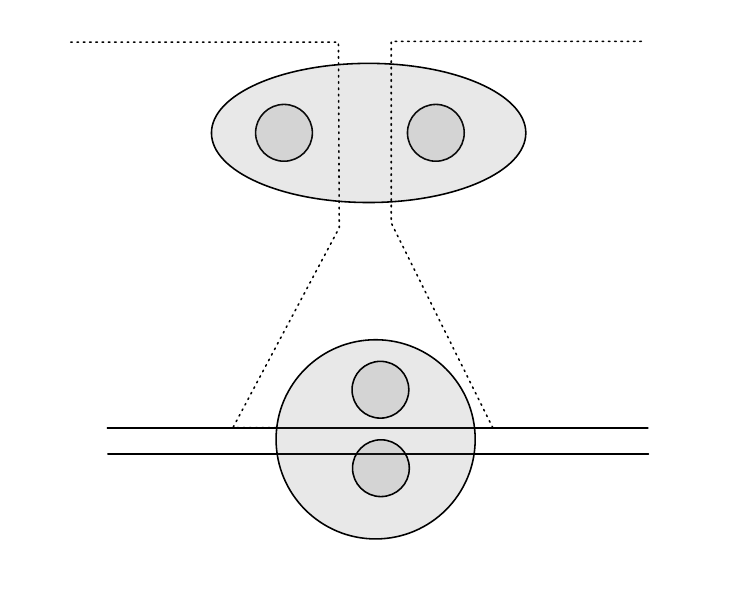 
        \caption{Sketch of the topological picture of the construction used in Theorem~\ref{ex-av-thm}.}
        \label{fig:thm-topo}
    \end{figure}

        Fix $S=\min\{T,3A_0/(8\pi)\}$. There exist compact simply-connected sets $\Pi_1,\Pi_2 \subseteq \R^2$ with smooth boundary such that
        \begin{itemize}
            \item $\mathcal{L}^2(\Pi_j)>3A_0/4$ for $j=1,2,$
            \item $\Pi_j \subseteq \Omega_j$ for $j=1,2$.
        \end{itemize}
        This is possible as $\Omega_2$ must have an area of at least $A_0$.  For $R>0$ set $R(S)=\sqrt{R^2+2(S+1)}$. Let $R_i>0$ be an increasing sequence such that $R_i\rightarrow \infty$ as $i\rightarrow\infty$. We may assume that for each $i\in\N$, we have 
        $$\Pi_1\cup\Pi_2 \subseteq B_{R_i(S)}(0).$$
        Fix $i\in\N$. Let $\Sigma^i$ be a compact simply-connected set with a smooth boundary such that
        \begin{itemize}
            \item $ B_{R_i(S)}(0) \subseteq \mathring{\Sigma^i}$,
            \item $\partial \Sigma^i$ has exactly two intersections with $\eta_0(\R)$ and exactly two intersections with $\gamma_0(\R)$.
        \end{itemize}
        Let $x_i^+,x_i^-\in\R$ be such that $x_i^-<x_i^+$ and $$\eta_0(x_i^+),\eta_0(x_i^-)\in \partial \Sigma^i.$$

        Topologically, the set $\Omega_1\backslash \Sigma^i$ looks like $(\R\times\R_{>0})\backslash \overline{B}_1(0)$ where $\R\times\R_{>0}$ corresponds to $\Omega_1$ and $\overline{B}_1(0)$ to $\Sigma^i$. Thus $\Omega_1\backslash \Sigma^i$ is an open simply-connected set and it has infinite area as $\Sigma^i$ is compact.

    Hence in $\Omega_1\backslash \Sigma^i$ one can find a compact simply-connected set $\Gamma^i$ with a smooth boundary such that $\mathcal{L}^2(\Gamma^i)\ge5\pi(S+1)$. Thus there exist compact simply-connected sets $\Gamma^i_j\subseteq \mathring{\Gamma}^i$, $j = 1,2$, with a smooth boundary such that
    \begin{itemize}
        \item $\mathcal{L}^2(\Gamma_j^i)\ge 2\pi(S+1)$ for $j=1,2$,
        \item $\Gamma^i_1\cap\Gamma^i_2 = \emptyset$.
    \end{itemize}
    Now connect $\eta_0(x_i^+)$ (resp. $\eta_0(x_i^-)$) with $\partial\Gamma^i$ with a smooth arc $\sigma_{i,1}^+$ (resp. $\sigma_{i,1}^-$) so that 
    \begin{itemize}
        \item $\mathring{(\sigma_{i,1}^+)},\mathring{(\sigma_{i,1}^-)}\subseteq \Omega_1\backslash (\Sigma^i \cup\Gamma^i)$,
        \item intersection at $\{q_{i,1}^+\} := \sigma_{i,1}^+\cap\Gamma^i$ (resp. $\{q_{i,1}^-\} := \sigma_{i,1}^-\cap\Gamma^i$) is transversal,
        \item $\sigma_{i,1}^+\cap\sigma_{i,1}^-=\emptyset$.
    \end{itemize}
     Here and below for a compact arc $\ell$, with $\mathring{\ell}$ we denote interior of $\ell$ as a manifold. Let $Q_i$ be the compact set one gets by the union of $\Sigma^i$, $\Gamma^i$ and the set enclosed by $\Sigma^i$, $\Gamma^i$ and both arcs $\sigma_{i,1}^+$, $\sigma_{i,1}^-$ (that is the unique compact simply-connected set whose boundary consists of both arcs $\sigma_{i,1}^+$, $\sigma_{i,1}^-$ and parts of the boundary of sets $\Sigma^i$, $\Gamma^i$ and contains both $\Sigma^i$ and $\Gamma_i$). Now take $q_{i,2}^+ \in \partial\Gamma^i$ (resp. $q_{i,2}^- \in \partial\Gamma^i$) and a smooth arc $\sigma_{i,2}^+$ (resp. $\sigma_{i,2}^-$) connecting it to $q_{i,1}^+ \in \partial\Gamma^i$ (resp. $q_{i,1}^- \in \partial\Gamma^i$) such that
    \begin{itemize}
        \item $\mathring{(\sigma_{i,2}^+)},\mathring{(\sigma_{i,2}^-)}\subseteq\mathring{\Gamma}^i$,
        \item $\sigma_{i,2}^+$ (resp. $\sigma_{i,2}^-$) intersects $\partial\Gamma^i$ transversely,
        \item $\sigma_{i,2}^+\cap\sigma_{i,2}^-=\emptyset$,
        \item $\sigma_{i,2}^+$ (resp. $\sigma_{i,2}^-$) splits $\mathring{\Gamma}^i$ into 2 domains, each of which contains exactly one of $\Gamma^i_1$ and $\Gamma^i_2$,
        \item $q_{i,2}^+,q_{i,2}^- \in \partial Q_i$.
    \end{itemize}
    Finally, let $\sigma_{i,3}^+$ (resp. $\sigma_{i,3}^-$) be any non-compact proper arc, starting at $q_{i,2}^+$ (resp. $q_{i,2}^-$) such that
    \begin{itemize}
        \item $\mathring{(\sigma_{i,3}^+)},\mathring{(\sigma_{i,3}^-)}\subseteq \R^2\backslash Q_i$,
        \item $\sigma_{i,3}^+$ (resp. $\sigma_{i,3}^-$) intersects $\partial\Gamma^i$ transversely,
        \item $\sigma_{i,3}^+\cap\sigma_{i,3}^-=\emptyset$,
        \item the curve
        \[
        \sigma_{i,3}^-\cup\sigma_{i,2}^-\cup\sigma_{i,1}^-\cup\eta_0([x_i^-,x_i^+])\cup\sigma_{i,1}^+\cup\
        \sigma_{i,2}^+\cup\sigma_{i,3}^+
        \]
        is locally-Lipschitz and divides $\R^2$ into two regions of infinite area.
    \end{itemize}
    Note that we allow $\sigma_{i,3}^+$ and $\sigma_{i,3}^-$ to potentially have intersections with $\gamma_0$. Finally we let $\eta_0^i$ be a proper parametrization of the proper curve
    \[
    \sigma_{i,3}^-\cup\sigma_{i,2}^-\cup\sigma_{i,1}^-\cup\eta_0([x_i^-,x_i^+])\cup\sigma_{i,1}^+\cup\
        \sigma_{i,2}^+\cup\sigma_{i,3}^+.
    \]
    By the existence theorem for non-compact proper embedded curves \cite{chou1998shortening}, there exists a uniformly-proper solution $\eta^i:\R\times[0,\infty)\rightarrow\R^2$ to (\ref{csf-eq1}) such that $\eta_0^i = \eta^i(\cdot,0)$. By noting that $\eta_0^i$ coincides with $\eta_0$ on $B_{R_i}(0)$, we can apply Proposition~\ref{fun-con-infin-ar} or Proposition~\ref{fun-con-fin-ar} to obtain a subsequence $\eta^{i_j}$ and a uniformly-proper embedded solution $\eta:\R\times I\rightarrow\R^2$ to \eqref{csf-eq1} with $\eta(\cdot,0)=\eta_0$ and $\eta^{i_j}\xrightarrow{g} \eta$ where $I=([0,T]\cap[0,A_0/(4\pi)))$.
    
    We claim that $\gamma(\cdot,t)$ and $\eta(\cdot,t)$ are disjoint for all $t\in I$. This will follow immediately from the following claim
    
    \textit{Claim:} If for some $t\in [0,S]$, $q\in \gamma(\cdot,t)\cap\eta^i(\cdot,t)$, then $q\notin \overline{B}_{R_i(0)}$, i.e. intersections between $\gamma$ and $\eta^i$ must stay outside $\overline{B}_{R_i}(0)$.
    \begin{proof}[Proof of the claim]
        Suppose $q\in \gamma(\cdot,t_0)\cap\eta^i(\cdot,t_0)$ for some $i\in\N$ and some $t_0\in[0,S]$. As $\eta^i_0$ agrees with $\eta_0$ on $B_{R_i}(0)$ we may assume $t_0>0$. 
        
        By Proposition~\ref{av-pr-obs} there exists $\vec{q}\in\mathcal{I}_{\gamma,\eta^i}$ such that $\vec{q}(t_0)=q$. Similarly by Proposition~\ref{av-pr-compact} there exists $\vec{q}_+\in\mathcal{I}_{\partial \Gamma^i(\cdot),\eta^i}$ (resp. $\vec{q}_-\in\mathcal{I}_{\partial \Gamma^i(\cdot),\eta^i}$) such that $\vec{q}_+(0)=q^+_{i,2}$ (resp. $\vec{q}_-(0)=q^-_{i,2}$) where $\partial\Gamma^i(\cdot)$ is evolving by the curve shortening flow. Note that these two intersection functions exist at least for times $[0,S]$. Indeed, letting $\partial\Sigma^i(t)$, $\partial\Pi_1(\cdot)$, $\partial\Pi_2(\cdot)$, $\partial\Gamma_1^i(\cdot)$ and $\partial\Gamma_2^i(\cdot)$ evolve by the curve shortening flow, the flows exist on $[0,S]$. By the avoidance principle with $\partial\Pi_1(\cdot)$ and $\partial\Pi_2(\cdot)$, $\eta_0^i(\cdot,t)$ must keep exactly two intersections with $\partial\Sigma^i(t)$ for all $t\in[0,S]$. Further by the avoidance principle $\partial\Gamma_1^i(\cdot)$ and $\partial\Gamma_2^i(\cdot)$ stay inside of $\partial\Gamma^i(t)$ for all $t\in[0,S]$. Thus, as initially arcs $\eta_0^i(\R)\cap\Gamma^i$ lie between $\Gamma^i_1$ and $\Gamma^i_2$ inside $\Gamma^i$, by the avoidance principle the arcs must lie between for all time and the two intersections must persist on $[0,S]$.
        
        Denote by $s(t),s_+(t),s_-(t) \in\R$ the unique parameters for which we have $\vec{q}(t)=\eta^i(s(t),t)$, $\vec{q}_+(t)=\eta^i(s_+(t),t)$ and $\vec{q}_-(t)=\eta^i(s_-(t),t)$ for each $t$ that $\vec{q}$, $\vec{q}_+$ and $\vec{q}_-$ are defined for. Note that by construction 
        $$\gamma(\R,0)\cap \eta^i_0([s_-(0),s_+(0)]) = \emptyset.$$
        Hence by Proposition~\ref{av-pr-obs} c) and d) there exists $t_1<t_0$, for which $\vec{q}(t_1)$ is defined so that either $s(t_1) < s_-(t_1)$ or $s(t_1) > s_+(t_1)$. Indeed, the intersection function of $\vec{q}$ has some interval $I$ for its domain. If the interval is closed on the left, apply c), otherwise d). Without loss of generality, assume the latter case $s(t_1) > s_+(t_1)$ (as we can reparameterize $\hat{\eta}^i(x,t)=\eta^i(-x,t)$ if needed).
        
        This implies that $s(t) > s_+(t)$ for all $t\in [t_1,t_0]$. If this is not the case, then by continuity $s(t_2) = s_+(t_2)$ for some $t_2 \in [t_1,t_0]$. But this would imply $\vec{q}(t_2)=\vec{q}_+(t_2)$ and in particular $\vec{q}(t_2) \in \gamma(\R,t_2)\cap \partial\Gamma^i(t_2)$. Yet by the avoidance principle this cannot happen as $\gamma(\cdot,0)$ and $\partial\Gamma^i$ do not intersect at time 0. Thus $s(t) > s_+(t)$ for all $t\in [t_1,t_0]$ and thus in particular $s(t_0) > s_+(t_0)$.

        By Proposition~\ref{av-pr-compact} and by the construction there are exactly 2 functions in the set $\mathcal{I}_{\partial \Sigma^i(\cdot),\eta^i}$ where $\partial\Sigma^i(\cdot)$ is evolving by the curve shortening flow. Let $\vec{q}_{+,2}\in\mathcal{I}_{\partial \Sigma^i(\cdot),\eta^i}$ (resp. $\vec{q}_{-,2}\in\mathcal{I}_{\partial \Sigma^i(\cdot),\eta^i}$) be such that $\vec{q}_{+,2}(0)=\eta_0(x_i^+)$ (resp. $\vec{q}_{-,2}(0)=\eta_0(x_i^-)$) and $s_{+,2}(t)\in\R$ (resp. $s_{-,2}(t)\in\R$) the unique parameters so that $\vec{q}_{+,2}(t)=\eta^i(s_{+,2}(t),t)$ (resp. $\vec{q}_{-,2}(t)=\eta^i(s_{-,2}(t),t)$) for each $t$ that $\vec{q}_{+,2}$ (resp. $\vec{q}_{-,2}$) is defined for. Since $B_{R_i(S)}(0)\subseteq\Sigma^i$ and $\Pi_1\cup\Pi_2 \subseteq B_{R_i(S)}(0)$, by the avoidance principle, the intersection between $\Sigma^i(t)$ and $\eta^i(\cdot,t)$ must persist and the intersection function must be defined at least on $[0,S]$. Then $s_{-,2}(t) < s_{+,2}(t)$ for all such $t$ and $s_{+,2}(0)<s_+(0)$. 
        
        By similar argument as above, since $\partial\Gamma^i(\cdot)$ and $\partial\Sigma^i(\cdot)$ are disjoint initially, they are disjoint for all time and thus $s_{+,2}(t)<s_+(t)$ for all $t$ they are both defined at. In particular we thus have $s_{+,2}(t_0)<s_+(t_0)<s(t_0)$. Hence $\vec{q}(t_0)=q$ must lie outside $\Sigma^i(t_0)$ where we denote by $\Sigma^i(t)$ the compact set enclosed by $\partial\Sigma^i(t)$. By construction $B_{R_i}(0)\subseteq \Sigma^i (t)$ for all $t\in[0,S]$ and thus $q\notin \overline{B}_{R_i}(0)$ as claimed.     
    \end{proof}

    Suppose now that $\gamma(\cdot,t)$ and $\eta(\cdot,t)$ are not pairwise non-intersecting for all $t\in I$, i.e., that there exist $t_0\in I$ and $q\in\gamma(\cdot,t_0)\cap\eta(\cdot,t_0)$. Then $t_0>0$ and by Angenent's arguments \cite{angenent1991parabolic} we can assume that the intersection is two-sided (if this is not the case we can go back to a slightly earlier time). Hence by local graphical convergence, for any $\varepsilon>0$ there exists $i_0$ big enough, so that for $i\ge i_0$ $\gamma(\cdot,t_0)$ and $\eta^i(\cdot,t_0)$ have an intersection in $B_\varepsilon(q)$. Taking $\varepsilon=1/2$ and $i\ge i_0$ such that $R_{i} \ge \|q\|_{\text{euc}}+1$, this gives a contradiction to the claim.
\end{proof}

As from \cite{chou1998shortening}, we call a proper $C^1$-curve $\gamma:\R\rightarrow\R^2$ \textit{asymptotically flat} if ${\nabla \gamma(x)}/{|\nabla \gamma(x)|}$ converges uniformly to some $\vec{s_1}\in S^1\subseteq\R^2$ at each end. It will be useful to us to prove the following lemma.

\begin{lemma}\label{lem-ar}
    Let $\gamma_0^i:\R\rightarrow\R^2$ for $i=1,2,\ldots,n$, $n\ge 2$ be pairwise non-intersecting proper asymptotically flat curves, each of which divides $\R^2$ into two regions of infinite area, such that $X(\gamma_0^1,\ldots,\gamma_0^n)$ exists (see Figure \ref{fig:lemma1}) and suppose $A_0 = A(\gamma_{0}^1,\ldots,\gamma_{0}^n)<\infty$. Then for the uniformly-proper solutions $\gamma^i : \R \times [0,\infty) \rightarrow \R^2$ to \eqref{csf-eq1} with $\gamma_0^i=\gamma^i(\cdot,0)$ it holds that all $\gamma^i(\cdot,t)$ are still pairwise non-intersecting and
    \[
    A(\gamma^1(\cdot,t),\ldots,\gamma^n(\cdot,t)) = A_0 + (n-2)\pi t
    \]
    for all $t>0$.
\end{lemma}
\begin{remark}
    The case when $n=1$ where one of the regions has finite area was mentioned in \cite[Proposition 3.3 (b)']{chou1998shortening} and also holds.
\end{remark}

\begin{proof}
    The curves $\gamma^i(\cdot,t)$ stay pairwise non-intersecting by Remark~\ref{av-pr-remark}. To see that
    \[
    A(\gamma^1(\cdot,t),\ldots,\gamma^n(\cdot,t)) = A_0 + (n-2)\pi t
    \]
    holds, carefully apply the change of area formula and the total signed curvature to directed angles formula.

    \begin{figure}[h]
    \centering
    
        \def\svgwidth{0.94\textwidth} 
        
\begingroup%
  \makeatletter%
  \providecommand\color[2][]{%
    \errmessage{(Inkscape) Color is used for the text in Inkscape, but the package 'color.sty' is not loaded}%
    \renewcommand\color[2][]{}%
  }%
  \providecommand\transparent[1]{%
    \errmessage{(Inkscape) Transparency is used (non-zero) for the text in Inkscape, but the package 'transparent.sty' is not loaded}%
    \renewcommand\transparent[1]{}%
  }%
  \providecommand\rotatebox[2]{#2}%
  \newcommand*\fsize{\dimexpr\f@size pt\relax}%
  \newcommand*\lineheight[1]{\fontsize{\fsize}{#1\fsize}\selectfont}%
  \ifx\svgwidth\undefined%
    \setlength{\unitlength}{353.97648609bp}%
    \ifx\svgscale\undefined%
      \relax%
    \else%
      \setlength{\unitlength}{\unitlength * \real{\svgscale}}%
    \fi%
  \else%
    \setlength{\unitlength}{\svgwidth}%
  \fi%
  \global\let\svgwidth\undefined%
  \global\let\svgscale\undefined%
  \makeatother%
  \begin{picture}(1,0.63727447)%
    \lineheight{1}%
    \setlength\tabcolsep{0pt}%
    \put(0,0){\includegraphics[width=\unitlength,page=1]{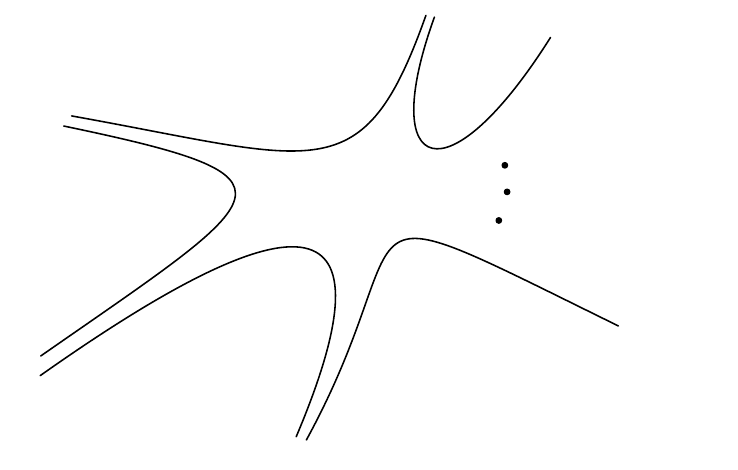}}%
    \put(0.39880292,0.45591238){\color[rgb]{0,0,0}\makebox(0,0)[lt]{\lineheight{1.25}\smash{\begin{tabular}[t]{l}$\gamma_0^1$\end{tabular}}}}%
    \put(0.26514342,0.35265113){\color[rgb]{0,0,0}\makebox(0,0)[lt]{\lineheight{1.25}\smash{\begin{tabular}[t]{l}$\gamma_0^2$\end{tabular}}}}%
    \put(0.36254304,0.2520048){\color[rgb]{0,0,0}\makebox(0,0)[lt]{\lineheight{1.25}\smash{\begin{tabular}[t]{l}$\gamma_0^3$\end{tabular}}}}%
    \put(0.54868457,0.27256698){\color[rgb]{0,0,0}\makebox(0,0)[lt]{\lineheight{1.25}\smash{\begin{tabular}[t]{l}$\gamma_0^4$\end{tabular}}}}%
    \put(0.58006891,0.46844844){\color[rgb]{0,0,0}\makebox(0,0)[lt]{\lineheight{1.25}\smash{\begin{tabular}[t]{l}$\gamma_0^n$\end{tabular}}}}%
    \put(0.38418742,0.35156887){\color[rgb]{0,0,0}\makebox(0,0)[lt]{\lineheight{1.25}\smash{\begin{tabular}[t]{l}$X(\gamma_0^1,\ldots,\gamma_0^n)$\end{tabular}}}}%
  \end{picture}%
\endgroup%
 
        \caption{Scheme of the setup of Lemma~\ref{lem-ar}.}
        \label{fig:lemma1}
    \end{figure}
    
\end{proof}

\begin{proof}[Proof of Proposition \ref{ar-est-pr}]
    Let $\gamma_0^1$, $\gamma_0^2$, $\gamma^1$, $\gamma^2$ be as in the statement. It is enough to prove that for every $\varepsilon>0$ there exist uniformly-proper mutually non-intersecting solutions $\eta_1, \eta_2:\R\times [0,T]\rightarrow\R^2$ to (\ref{csf-eq1}), such that
    \begin{equation} \label{th1-pf-cond1}
        \gamma^1(\R,t)\cup\gamma^2(\R,t)\subseteq X(\eta_1(\cdot,t),\eta_2(\cdot,t))
    \end{equation}
    and
    \begin{equation} \label{th1-pf-cond2}
        A(\eta_1(\cdot,t),\eta_2(\cdot,t)) \le \varepsilon + A_0 + 2\pi t
    \end{equation}
    for every $t\in(0,T]$.

    Let $\varepsilon>0$. Take any two smooth non-intersecting embedded proper curves $\eta_{0,1},\eta_{0,2}:\R\rightarrow\R^2$ such that
     \[
        \gamma_0^1(\R)\cup\gamma_0^2(\R)\subseteq X(\eta_{0,1},\eta_{0,2})
    \]
    and $A(\eta_{0,1},\eta_{0,2})\le \varepsilon+A_0$. 
    
    Note that $A_0<\infty$ implies that $\eta_{0,1}$ and $\eta_{0,2}$ both divide $\R^2$ into two regions of infinite area. Let $\Omega_1$ be the unique open connected component of $\R^2\backslash(\gamma_0^1(\R)\cup\gamma_0^2(\R))$ with infinite area containing $\eta_{0,1}(\R)$. It can be easy to see, that $ \partial\Omega_1$ is an image of a non-compact proper embedded locally-rectifiable curve. Similarly, let $\Omega_2$ be the unique open connected component of $\R^2\backslash(\gamma_0^1(\R)\cup\gamma_0^2(\R))$ with infinite area containing $\eta_{0,2}(\R)$ where $ \partial\Omega_2$ is an image of a non-compact proper embedded locally-rectifiable curve.
    
     Let $R_i>0$ be increasing sequence so that $R_i \rightarrow\infty$ as $i \rightarrow\infty$ and take $R_i>0$ big enough to define the approximating sequences $\eta_{0,1}^i$, (resp. $\eta_{0,2}^i$) as in the proof of Theorem~\ref{ex-av-thm} where $\partial\Omega_1$ (resp. $\partial\Omega_2$) takes the role of $\gamma_0$ from the proposition, but pick arcs $\sigma_{i,3}^\pm$ in such a way that $\eta_{0,1}^i$ and $\eta_{0,2}^i$ are non-intersecting and asymptotically flat (note that the construction gives us a lot of freedom in choosing these final arcs). See Figure~\ref{fig:theorem2} for the sketch of the final construction.

    \begin{figure}[h]
    \centering
    
        \def\svgwidth{0.94\textwidth} 
        
        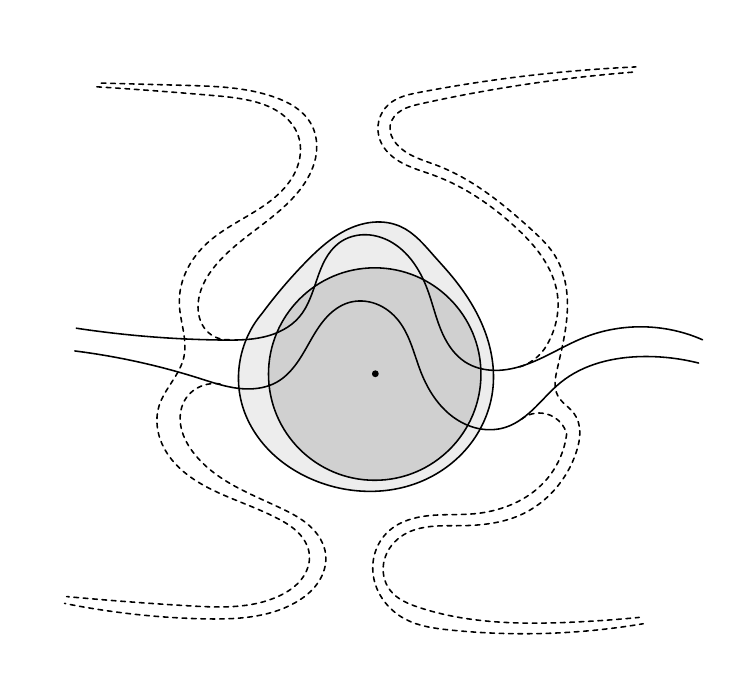 
        \caption{Sketch of the construction used in Proposition~\ref{ar-est-pr}.}
        \label{fig:theorem2}
    \end{figure}
    
    Let $R'_i>0$ be another increasing sequence for which $R'_i \rightarrow\infty$ as $i \rightarrow\infty$ and again denote $R'_i(T)=\sqrt{{R_i'}^2+2(T+1)}$. For every $i\in\N$ take a compact simply-connected set $K_i$ with a smooth boundary so that
    \begin{itemize}
        \item $\overline{B}_{R_i'(T)}(0)\subseteq \mathring{K_i}$,
        \item  $\partial K_i$ intersects $\eta_{0,1}$ exactly twice and $\eta_{0,2}$ exactly twice.
    \end{itemize}
    By dropping to a subsequence if needed, we may assume that $\eta_{0,1}^i$ (resp. $\eta_{0,2}^i$) coincide on $K_i$ with $\eta_{0,1}$ (resp. $\eta_{0,2}$).
    
    As 
    $$\mathcal{L}^2(X(\eta_{0,1},\eta_{0,2})\cap K_i)< \mathcal{L}^2(X(\eta_{0,1},\eta_{0,2}))=A(\eta_{0,1},\eta_{0,2})\le \varepsilon + A_0$$
    there exist proper, asymptotically flat curves $\eta_{0,3}^i$ and $\eta_{0,4}^i$ so that
    \begin{itemize}
        \item $\eta_{0,1}^i$, $\eta_{0,2}^i$, $\eta_{0,3}^i$ and $\eta_{0,4}^i$ are pairwise non-intersecting
        \item $X(\eta_{0,1}^i,\eta_{0,2}^i,\eta_{0,3}^i,\eta_{0,4}^i)$ exists with $A(\eta_{0,1}^i,\eta_{0,2}^i,\eta_{0,3}^i,\eta_{0,4}^i)\le\varepsilon + A_0$,
        \item $\eta_{0,3}^i(\R)\cup \eta_{0,4}^i(\R) \subseteq \R^2\backslash K_i$.
    \end{itemize}
    Applying Lemma~\ref{lem-ar}  we get that for the unique uniformly-proper solutions $\eta_j^i : \R \times [0,\infty) \rightarrow \R^2$ to \eqref{csf-eq1} with $\eta_{0,j}^i=\eta^i_j(\cdot,0)$ for $j=1,2,3,4$ it holds that $\eta_{j}^i(\cdot,t)$, $j=1,2,3,4$ are still pairwise non-intersecting and
    \begin{equation}\label{pr-pf-t-ar}
        A(\eta_{1}^i(\cdot,t),\eta_{2}^i(\cdot,t),\eta_{3}^i(\cdot,t),\eta_{4}^i(\cdot,t)) \le \varepsilon + A_0 + 2\pi t
    \end{equation}
    for all $t>0$.
    
    By finishing the argument in the proof of Theorem~\ref{ex-av-thm} by for each $\eta_{0,1}$ and $\eta_{0,2}$ proving the claim for both $\gamma_1$ and $\gamma_2$  we obtain the subsequences $\eta^{i_j}_1$, $\eta^{i_j}_2$ and uniformly-proper embedded solutions $\eta_1,\eta_2:\R\times[0,T]\rightarrow\R^2$ to \eqref{csf-eq1} with $\eta_1(\cdot,0)=\eta_{0,1}$, $\eta_2(\cdot,0)=\eta_{0,2}$ and $\eta^{i_j}_1\xrightarrow{g} \eta_1$, $\eta^{i_j}_2\xrightarrow{g} \eta_2$ and both $\eta_1(\cdot,t)$ and $\eta_2(\cdot,t)$ are non-intersecting with both $\gamma_1(\cdot,t)$ and $\gamma_2(\cdot,t)$ for all $t\in [0,T]$. Thus condition \eqref{th1-pf-cond1} is satisfied.
    
    Denote $X(t) = X(\eta_1(\cdot,t), \eta_2(\cdot,t))$, $X_i(t)=X(\eta^i_1(\cdot,t),\eta^i_2(\cdot,t))$ and $A(t)=A(\eta_1(\cdot,t), \eta_2(\cdot,t))$. By $\chi_A$ denote the indicator function of the set $A\subseteq\R^2$. Then
    \begin{align*}
        A(t) &= \int_{\R^2}\chi_{X(t)}\d\mathcal{L}^2 \\
        &=\lim_{R\rightarrow \infty} \int_{\R^2}\chi_{X(t)\cap B_R(0)}\d\mathcal{L}^2 \\
        &=\lim_{R\rightarrow \infty}\lim_{j\rightarrow\infty} \int_{\R^2}\chi_{X_{i_j}(t)\cap B_R(0)}\d\mathcal{L}^2 \\
        &\le \limsup_{R\rightarrow \infty}\limsup_{j\rightarrow\infty} A(\eta_{1}^{i_j}(\cdot,t),\eta_{2}^{i_j}(\cdot,t),\eta_{3}^{i_j}(\cdot,t),\eta_{4}^{i_j}(\cdot,t)) \\
        &\le\limsup_{R\rightarrow \infty}\limsup_{j\rightarrow\infty}  (\varepsilon+A_0+2\pi t) \\
        &=\varepsilon+A_0+2\pi t,
    \end{align*}
    where we used $\chi_{X_{i_j}(t)\cap B_R(0)}\overset{a.e.}{\rightarrow}\chi_{X(t)\cap B_R(0)}$ by the local graphical convergence and the disjointness of curves in the third line, the fact that
    \[
    X_{i}(t)\cap B_R(0) \subseteq X(\eta_{1}^i(\cdot,t),\eta_{2}^i(\cdot,t),\eta_{3}^i(\cdot,t),\eta_{4}^i(\cdot,t))
    \]
    holds for all $i$ big enough for which $R'_i > R$ by the avoidance principle in the fourth line  and \eqref{pr-pf-t-ar} in the fifth. Thus condition \eqref{th1-pf-cond2} is satisfied and the proof is finished.
\end{proof}

\begin{proof}[Proof of Proposition \ref{ex-area-pr}]
    Let $\gamma_0$, $\eta_0$, $A_0$ be as in the statement. We will again be constructing approximating sequences, final sketch of which can be seen in Figure~\ref{fig:prop2}. 
    
    \begin{figure}[h]
    \centering
    
        \def\svgwidth{0.94\textwidth} 
        
\begingroup%
  \makeatletter%
  \providecommand\color[2][]{%
    \errmessage{(Inkscape) Color is used for the text in Inkscape, but the package 'color.sty' is not loaded}%
    \renewcommand\color[2][]{}%
  }%
  \providecommand\transparent[1]{%
    \errmessage{(Inkscape) Transparency is used (non-zero) for the text in Inkscape, but the package 'transparent.sty' is not loaded}%
    \renewcommand\transparent[1]{}%
  }%
  \providecommand\rotatebox[2]{#2}%
  \newcommand*\fsize{\dimexpr\f@size pt\relax}%
  \newcommand*\lineheight[1]{\fontsize{\fsize}{#1\fsize}\selectfont}%
  \ifx\svgwidth\undefined%
    \setlength{\unitlength}{354.51821154bp}%
    \ifx\svgscale\undefined%
      \relax%
    \else%
      \setlength{\unitlength}{\unitlength * \real{\svgscale}}%
    \fi%
  \else%
    \setlength{\unitlength}{\svgwidth}%
  \fi%
  \global\let\svgwidth\undefined%
  \global\let\svgscale\undefined%
  \makeatother%
  \begin{picture}(1,0.68609293)%
    \lineheight{1}%
    \setlength\tabcolsep{0pt}%
    \put(0,0){\includegraphics[width=\unitlength,page=1]{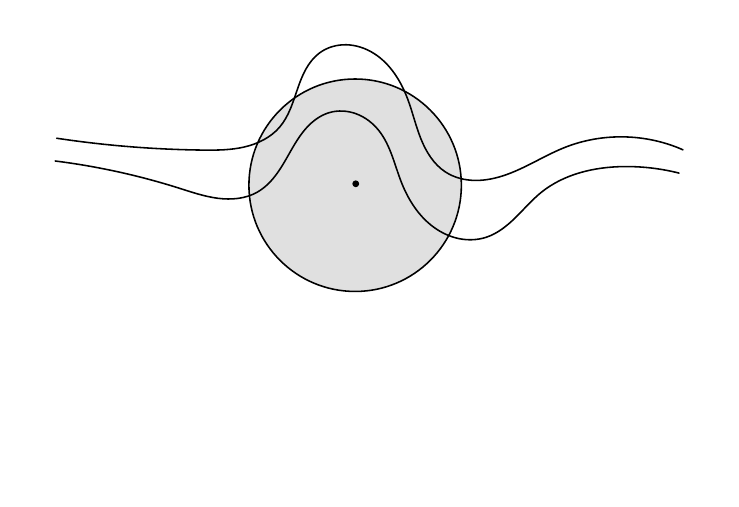}}%
    \put(0.4184614,0.3608085){\color[rgb]{0,0,0}\makebox(0,0)[lt]{\lineheight{1.25}\smash{\begin{tabular}[t]{l}$B_{R_i}(0)$\end{tabular}}}}%
    \put(0,0){\includegraphics[width=\unitlength,page=2]{prop2-figure.pdf}}%
    \put(0.8031395,0.5191486){\color[rgb]{0,0,0}\makebox(0,0)[lt]{\lineheight{1.25}\smash{\begin{tabular}[t]{l}$\gamma_{0}$\end{tabular}}}}%
    \put(0.8085424,0.42622011){\color[rgb]{0,0,0}\makebox(0,0)[lt]{\lineheight{1.25}\smash{\begin{tabular}[t]{l}$\eta_{0}$\end{tabular}}}}%
    \put(0.66972962,0.11422573){\color[rgb]{0,0,0}\makebox(0,0)[lt]{\lineheight{1.25}\smash{\begin{tabular}[t]{l}$\gamma_{0}^i$\end{tabular}}}}%
    \put(0.66855947,0.04929305){\color[rgb]{0,0,0}\makebox(0,0)[lt]{\lineheight{1.25}\smash{\begin{tabular}[t]{l}$\eta_{0}^i$\end{tabular}}}}%
  \end{picture}%
\endgroup%
 
        \caption{Sketch of the construction used in Proposition \ref{ex-area-pr}.}
        \label{fig:prop2}
    \end{figure}
    
    Let $R_i>0$ be an increasing sequence so that $R_i \rightarrow\infty$ as $i \rightarrow\infty$. Without loss of generality assume that all $R_i$ are big enough so that $$B_{R_i}(0)\cap\gamma_0(\R)\neq \emptyset \text{ and } B_{R_i}(0)\cap\eta_0(\R)\neq \emptyset.$$
    By the properness of $\gamma_0$ there exist $x_i^+,x_i^-\in\R$, so that 
    $$\gamma_0(x_i^+),\gamma_0(x_i^-)\in \partial B_{R_i}(0)$$
    and $\gamma_0(x)\notin \overline{B_{R_i}(0)}$ for $x\in \R\backslash[x_i^-,x_i^+]$ and similarly from the properness of $\eta_0$ there exist $y_i^+,y_i^-\in\R$, so that $$\eta_0(y_i^+),\eta_0(y_i^-)\in \partial B_{R_i}(0)$$
    and $\eta_0(x)\notin \overline{B_{R_i}(0)}$ for $x\in \R\backslash[y_i^-,y_i^+]$. Now we take smooth arcs $\gamma^i_+$, $\gamma^i_-$, $\eta^i_+$, $\eta^i_-$ starting from $\gamma_0(x_i^+)$, $\gamma_0(x_i^-)$, $\eta_0(y_i^+)$, $\eta_0(y_i^-)$ respectively such that
    \begin{itemize}
        \item curves
        $$\gamma^i_0 := \gamma^i_-\cup\gamma_0([x_i^-,x_i^+])\cup\gamma^i_+ \ \text{ and } \ \eta^i_0:=\eta^i_-\cup\eta_0([y_i^-,y_i^+]])\cup\eta^i_+$$
        are embedded, smooth, mutually non-intersecting, that both divide $\R^2$ into two regions of infinite area,
        \item $\gamma_0^i$ and $\eta_0^i$ enclose a region with area $A_i=A(\gamma_0^i,\eta_0^i)\le A_0$,
        \item $\gamma_0^i$ and $\eta_0^i$ are asymptotically flat.
    \end{itemize}
    Thus by the existence theorem for non-compact proper embedded curves \cite{chou1998shortening}, there exist unique uniformly-proper solutions $\gamma^i,\eta^i : \R \times [0,\infty) \rightarrow \R^2$ to (\ref{csf-eq1}) with $\gamma^i_0=\gamma^i(\cdot,0)$, $\eta^i_0=\eta^i(\cdot,0)$ and from Lemma \ref{lem-ar} we have 
    \begin{equation}\label{pr-pf-ar}
     A(\gamma^i(\cdot,t), \eta^i(\cdot,t))=A_i   
    \end{equation}
    for all $t>0$. We can apply Proposition~\ref{fun-con-infin-ar} to obtain  subsequences $\gamma^{i_j}$, $\eta^{i_j}$ and uniformly-proper embedded solutions $\gamma,\eta:\R\times[0,T_0)\rightarrow\R^2$ to \eqref{csf-eq1} with $\gamma(\cdot,0)=\gamma_{0}$, $\eta(\cdot,0)=\eta_{0}$ and $\gamma^{i_j}\xrightarrow{g} \gamma$, $\eta^{i_j}\xrightarrow{g} \eta$, where $T_0=\min\{A(\gamma_0),A(\eta_0)\}/(4\pi)$.
    
    Since $\gamma^i(\cdot,t)$ and $\eta^i(\cdot,t)$ are mutually non-intersecting for all $t\in[0,T]$, in the limit the intersections between $\gamma(\cdot,t)$ and $\eta(\cdot,t)$ may at most be one sided. But one sided intersections are ruled out by the strong maximal principle, and thus $\gamma(\cdot,t)$ and $\eta(\cdot,t)$ are mutually non-intersecting for all $t\in[0,T]$.
    
    We now repeat the argument of the proof of Proposition~\ref{ar-est-pr} but now in the simpler case. We denote $X(t) = X(\gamma(\cdot,t), \eta(\cdot,t))$ and $X_i(t)=X(\gamma_i(\cdot,t),\eta_i(\cdot,t))$. Further let $A(t)=A(\gamma(\cdot,t), \eta(\cdot,t))$. By $\chi_A$ denote the indicator function of the set $A\subseteq\R^2$. Then
    \begin{align*}
        A(t) &= \int_{\R^2}\chi_{X(t)}\d\mathcal{L}^2 \\
        &=\lim_{R\rightarrow \infty} \int_{\R^2}\chi_{X(t)\cap B_R(0)}\d\mathcal{L}^2 \\
        &=\lim_{R\rightarrow \infty}\lim_{j\rightarrow\infty} \int_{\R^2}\chi_{X_{i_j}(t)\cap B_R(0)}\d\mathcal{L}^2 \\
        &\le \limsup_{R\rightarrow \infty}\limsup_{j\rightarrow\infty} A(\gamma^{i_j}(\cdot,t), \eta^{i_j}(\cdot,t)) \\
        &=\limsup_{R\rightarrow \infty}\limsup_{j\rightarrow\infty}  A_{i_j} \\
        &\le A_0,
    \end{align*}
    where we used $\chi_{X_{i_j}(t)\cap B_R(0)}\overset{a.e.}{\rightarrow}\chi_{X(t)\cap B_R(0)}$ by the local graphical and the disjointness of curves in the third line and \eqref{pr-pf-ar} in the fifth.
\end{proof}

\begin{proof}[Proof of Theorem \ref{l1-uniq-th}]
    Let the functions $u,v\in C^\infty_{\text{loc}}(\R\times(0,T])$ be as above. By \cite[Proposition 4.3.38]{sobnack2024geometric} we have
\[
\|u(\cdot,t)-v(\cdot,t)\|_{L^1(\R)}\le2\pi t
\]
for all $t\in [0,T]$.

Let $0<\varepsilon<T$. Then $\|u(\cdot,\varepsilon)-v(\cdot,\varepsilon)\|_{L^1(\R)}\le2\pi \varepsilon$. Since $u(\cdot,\varepsilon)$ and $v(\cdot,\varepsilon)$ are smooth, there exist $f^+_0, f^-_0 \in C^\infty_{\text{loc}}(\R)$ such that
\[
f^-_0 < \min{\{u(\cdot,\varepsilon),v(\cdot,\varepsilon)\}}\le \max{\{u(\cdot,\varepsilon),v(\cdot,\varepsilon)\}} < f^+_0
\]
and
\begin{equation}\label{eps-dif}
   \|f^+_0-f^-_0\|_{L^1(\R)}\le4\pi \varepsilon. 
\end{equation}

There exist solutions $f^+,f^-\in C^\infty_{\text{loc}}(\R\times[\varepsilon,\infty))$ to the equation \eqref{gcsf-eq} such that $f_0^+ = f^+(\cdot,\varepsilon)$ and $f_0^- = f^-(\cdot,\varepsilon)$ which are unique in the class of uniformly-proper solutions of \eqref{csf-eq1}.

Applying Theorem \ref{ex-av-thm} with $u$ and $v$ taking the role of $\gamma$ and with $f^+_0$ and $f^-_0$ taking the role of $\eta_0$ and noting the uniqueness of $f^+$ and $f^-$, we get that $f^+(\cdot,t)$ stays disjoint from $u(\cdot,t)$ and $v(\cdot, t)$ for all $t\in[\varepsilon,T]$ and that $f^-(\cdot,t)$ stays disjoint from $u(\cdot,t)$ and $v(\cdot, t)$ for all $t\in[\varepsilon, T]$. Hence for every $t\in[\varepsilon,T]$
\[
f^-(\cdot,t) < \min{\{u(\cdot,t),v(\cdot,t)\}}\le \max{\{u(\cdot,t),v(\cdot,t)\}} < f^+(\cdot,t)
\]
This implies that
\begin{equation}\label{area-dif}
  \|u(\cdot,t)-v(\cdot,t)\|_{L^1(\R)}\le\|f^+(\cdot,t)-f^-(\cdot,t)\|_{L^1(\R)}  
\end{equation}
for all $t\in [\varepsilon,T]$.

Applying Proposition~\ref{ex-area-pr} with $f^+_0$ and $f^-_0$ taking the role of $\gamma_0$ and $\eta_0$ respectively, again noting the uniqueness of $f^+$ and $f^-$ and \eqref{eps-dif} we get
\[
\|f^+(\cdot,t)-f^-(\cdot,t)\|_{L^1(\R)} \le \|f^+_0-f^-_0\|_{L^1(\R)}\le 4\pi\varepsilon
\]
for all $t\ge\varepsilon$. Combining this with \eqref{area-dif} we finally get
\[
\|u(\cdot,t)-v(\cdot,t)\|_{L^1(\R)}\le 4\pi\varepsilon
\]
for every $t\in[\varepsilon,T]$. As we let $\varepsilon\rightarrow0$ this implies that $u(\cdot,t)=v(\cdot,t)$ for all $t\in(0,T]$.

\end{proof}

\medskip
\noindent\textit{Tool use statement:} The problems considered, the proofs, the text, the figures are due to the author. Commercially available models of ChatGPT were used to find errors and typos in the text. 

\medskip
\noindent\textit{Support:} The author gratefully acknowledges the financial support of
the University of Warwick.

\printbibliography

@phdthesis{sobnack2024geometric,
  title={Geometric regularity properties of the Curve Shortening Flow},
  author={Sobnack, Arjun},
  year={2024},
  school={University of Warwick}
}

@article{chou1998shortening,
  title={Shortening complete plane curves},
  author={Chou, Kai-Seng and Zhu, Xi-Ping},
  journal={Journal of Differential Geometry},
  volume={50},
  number={3},
  pages={471--504},
  year={1998},
  publisher={Lehigh University}
}

@article{gage1986heat,
  title={The heat equation shrinking convex plane curves},
  author={Gage, Michael and Hamilton, Richard S},
  journal={Journal of Differential Geometry},
  volume={23},
  number={1},
  pages={69--96},
  year={1986},
  publisher={Lehigh University}
}

@article{grayson1987heat,
  title={The heat equation shrinks embedded plane curves to round points},
  author={Grayson, Matthew A},
  journal={Journal of Differential Geometry},
  volume={26},
  number={2},
  pages={285--314},
  year={1987},
  publisher={Lehigh University}
}

@phdthesis{peachey2022geometric,
  title={Geometric flows without boundary data at infinity},
  author={Peachey, Luke Thomas},
  year={2022},
  school={University of Warwick}
}

@article{angenent1991parabolic,
  title={Parabolic equations for curves on surfaces: Part II. Intersections, blow-up and generalized solutions},
  author={Angenent, Sigurd},
  journal={Annals of Mathematics},
  volume={133(1)},
  pages={171--215},
  year={1991},
  publisher={JSTOR}
}

@article{angenent1988solution,
  title={The zero set of a solution of a parabolic equation},
  author={Angenent, Sigurd},
  journal={J. Reine Angew. Math},
  volume={390},
  pages={79--96},
  year={1988}
}

@article{chou2020general,
  title={General initial data for a class of parabolic equations including the curve shortening problem.},
  author={Chou, Kai-Seng and Kwong, Ying-Chuen},
  journal={Discrete \& Continuous Dynamical Systems: Series A},
  volume={40},
  number={5},
  pages={2963--2986},
  year={2020}
}

\end{document}